\documentclass[11pt,a4paper]{article}
\usepackage[margin=1in]{geometry}
\usepackage[T1]{fontenc}
\usepackage{lmodern}
\usepackage{amsmath,amsthm,amssymb}
\usepackage{enumitem,graphicx,xcolor,tikz}
\usetikzlibrary{calc,arrows.meta,decorations.markings,decorations.pathreplacing}
\usepackage[hidelinks]{hyperref}
\hypersetup{pdftitle={Deleting disjoint paths of length at most two from planar graphs},
            pdfauthor={Xinbo Xu and Xuding Zhu}}

\newtheorem{theorem}{Theorem}
\newtheorem{corollary}[theorem]{Corollary}

\theoremstyle{definition}
\newtheorem{definition}[theorem]{Definition}

\newcommand{\aug}{\widehat{H}}
\definecolor{arcblue}{HTML}{18568E}
\definecolor{edgered}{HTML}{AE332B}
\tikzset{
  cho/.style={line width=.55pt,draw=black,line join=round,line cap=round,
              every node/.style={text=black,inner sep=1.9pt,font=\small}},
  dotpt/.style={circle,draw=black,fill=black,inner sep=0pt,minimum size=3.65pt},
  seam/.style={line width=1.05pt},
  subp/.style={dash pattern=on 2.55pt off 2pt},
  oldarr/.style={draw=arcblue,postaction={decorate,decoration={markings,
              mark=at position .52 with {\arrow{Stealth[length=5.5pt,width=5pt]}}}}},
  newarr/.style={draw=arcblue,line width=1.22pt,postaction={decorate,decoration={markings,
              mark=at position .58 with {\arrow{Stealth[length=6.6pt,width=6.2pt]}}}}}}
\newcommand{\markpt}[3]{\node[dotpt,label=#2:{$#3$}] at (#1){};}
\newcommand{\emptypt}[3]{\node[dotpt,fill=white,minimum size=4.3pt,label=#2:{$#3$}] at (#1){};}

\title{Decomposing a planar graph into vertex-disjoint paths of length at most two and a 3-degenerate graph}
\author{
Xinbo Xu\thanks{Zhejiang Normal University, China.
Email: xuxinbo@zjnu.edu.cn}
\quad and \quad
Xuding Zhu\thanks{Zhejiang Normal University, China.
Partially supported by Grant: NSFC 12371359.
Email: xdzhu@zjnu.edu.cn}
}
\date{}

\begin{document}
\maketitle

\begin{abstract}
Cho, Choi, Kim, Park, Shan and Zhu proved that the edge set of every planar graph can be partitioned into two sets, one inducing a $3$-degenerate graph and the other inducing a graph of maximum degree at most $2$.
This paper strengthens this result and proves that every planar graph $G$ has a spanning linear forest $H$ in which each component is a path of length at most $2$ such that $G-E(H)$ is $3$-degenerate, where the length $2$ cannot be replaced by $1$.
As a consequence, every planar graph $G$ on $n$ vertices has a matching $M$ with $|M|\le\lfloor n/3\rfloor$ such that $G-M$ is $4$-degenerate.
\end{abstract}


\section{Introduction}

All graphs in this paper are finite and simple.
A graph $G$ is \emph{$d$-degenerate} if every nonempty subgraph of $G$ has a vertex of degree at most $d$.
Given nonnegative integers $d$ and $h$, a \emph{$(d,h)$-decomposition} of a graph $G$ is a partition of $E(G)$ into two sets $E_1$ and $E_2$ such that $E_1$ induces a $d$-degenerate graph and $E_2$ induces a graph of maximum degree at most $h$.
We say $G$ is \emph{$(d,h)$-decomposable} if $G$ has a $(d,h)$-decomposition.

Decompositions of planar graphs of this type were studied by Cho, Choi, Kim, Park, Shan and Zhu~\cite{Cho}.
Among other results, they proved that every planar graph is $(4,1)$-decomposable and $(3,2)$-decomposable.
Both results are sharp, as a planar graph of minimum degree $5$ is neither $(4,0)$-decomposable nor $(3,1)$-decomposable.

Let $(E_1,E_2)$ be a $(3,2)$-decomposition of a planar graph $G$.
Each component of the graph induced by $E_2$ is either a path or
a cycle. The length of a path is the number of its edges
and an isolated vertex is a path of length $0$. Can we always choose the decomposition such that $E_2$ induces a
\emph{linear forest}, that is, a disjoint union of paths?
If so, can the lengths of these paths be bounded by a constant independent of $G$? In this paper, we answer both questions in the affirmative, and show that paths of length at most 2 suffice.

\begin{theorem}\label{main}
Every planar graph $G$ has a spanning linear forest $H$ such that each component of $H$ is a path of length at most $2$ and $G-E(H)$ is $3$-degenerate.
\end{theorem}

The length $2$ in Theorem~\ref{main} cannot be replaced by $1$.
Indeed, if each component of a spanning subgraph $H$ of $G$ is a path of length at most $1$, then $E(H)$ is a matching of $G$.
Assume $G$ is the icosahedron, which is a $5$-regular planar graph.
For any matching $M$ of $G$, the graph $G-M$ has minimum degree at least $4$, and hence is not $3$-degenerate.

Theorem~\ref{main} is also related to decompositions of planar graphs into forests. The \emph{arboricity} of a graph $G$ is the least integer $k$
such that $G$ is the union of $k$ forests.
Every planar graph has arboricity at most $3$.
By a theorem of Laso\'n, Bosek, Gutowski and Przyby\l o~\cite{Lason}, every graph of arboricity at most $3$ is $(3,2)$-decomposable. And by the Arboricity Theorem of Nash-Williams~\cite{NW}, the edge set of every planar graph can be partitioned into three forests.
Gon\c{c}alves~\cite{Goncalves} proved that one of the three forests can be required to have maximum degree at most $4$.
One may ask whether one of the three forests can be required to have components of bounded order.
The answer is negative.
Assume $G$ is a planar triangulation on $n$ vertices, and $F_1,F_2,F_3$ are spanning forests of $G$ whose edge sets form a partition of $E(G)$.
As $|E(G)|=3n-6$ and each forest has at most $n-1$ edges, each $F_i$ has at least $3n-6-2(n-1)=n-4$ edges, and hence has at most $4$ components.
So each $F_i$ has a component of order at least $n/4$.
On the other hand, the union of two forests is $3$-degenerate, because each of its subgraphs on $t\ge1$ vertices has at most $2(t-1)$ edges, and hence has a vertex of degree at most $3$.
Theorem~\ref{main} shows that if the union of two forests is replaced by a $3$-degenerate graph, then the remaining forest can be required to have all its components of order at most $3$.

As mentioned above, every planar graph is $(4,1)$-decomposable~\cite{Cho}, i.e., every planar graph $G$ has a matching $M$ such that $G-M$ is $4$-degenerate.
The following corollary shows that $M$ can be chosen with $|M|\le\lfloor n/3\rfloor$.

\begin{corollary}\label{match}
Every planar graph $G$ on $n$ vertices has a matching $M$ with $|M|\le\lfloor n/3\rfloor$ such that $G-M$ is $4$-degenerate.
\end{corollary}

Same as in \cite{Cho}, the proof of Theorem~\ref{main} uses the inductive argument of Thomassen~\cite{Thomassen} in his proof of the $5$-choosability of planar graphs.
We prove a stronger and more technical statement about near-triangulations (Theorem~\ref{boundary}), in which the vertices on the boundary are subject to more restrictive conditions. The technical statement is given in Section~\ref{sec:boundary}, where Theorem~\ref{main} is derived from it.
We prove Theorem~\ref{boundary} and Corollary~\ref{match}
in Section~\ref{sec:proof}.

\section{Stronger statement}\label{sec:boundary}

A \emph{near-triangulation} is a $2$-connected planar graph in which every bounded face is a triangle.
Assume $G$ is a near-triangulation.
The boundary of the outer face of $G$ is a cycle, called the \emph{boundary cycle} of $G$.
The vertices of the boundary cycle are \emph{boundary vertices} of $G$, and the other vertices are \emph{interior vertices} of $G$.
A \emph{chord} of a cycle $C$ in $G$ is an edge of $G$ not in $C$ with both end vertices on $C$.

A \emph{rooted near-triangulation} is a triple $(G;x,y)$, where $G$ is a near-triangulation and $xy$ is an edge of the boundary cycle $C$ of $G$.
The vertices $x$ and $y$ are called the \emph{roots}.

In the rest of this section, $(G;x,y)$ is a rooted near-triangulation with boundary cycle $C$.
Let $P=C-xy$, which is a path from $x$ to $y$.
For two distinct vertices $u,v$ of $C$, we write $u<v$ if $u$ precedes $v$ on $P$, and we write $u\le v$ if $u<v$ or $u=v$.
Thus $x$ is the first vertex and $y$ is the last vertex of $C$.
For $s\le t$, denote by $P[s,t]$ the subpath of $P$ from $s$ to $t$.

For each $z\in V(C)\setminus\{x,y\}$, let $r_G(z)$ be the
least vertex of $N_G(z)\cap V(C)$ (with respect to the order defined above).
As the vertex preceding $z$ on $P$ is a neighbour of $z$, we have $r_G(z)<z$.
Note that the edge $r_G(z)z$ is either an edge of $C$ or a chord of $C$.
When the graph $G$ is clear from the context, we write $r(z)$ for $r_G(z)$.

Let $H$ be a spanning subgraph of $G$ and let $D$ be an orientation of $G-E(H)$.
We call the edges of $H$ \emph{red edges}.
A vertex $v\in V(C)-\{x,y\}$ is \emph{full} if $d_D^+(v)=2$.
Let $\aug$ be obtained from $H$ by attaching a \emph{virtual leaf} $v^*$ to each full vertex $v$.

\begin{definition}\label{nice}

We call $(D,H)$ a \emph{nice pair} of $G$ with respect to $(G;x,y)$ if the following conditions hold:
\begin{enumerate}[label=\textup{(N\arabic*)},leftmargin=3.2em]
\item $D$ is acyclic, $d_D^+(v)\le2$ for each boundary vertex $v$ of $G$, and $d_D^+(v)\le3$ for each interior vertex $v$ of $G$.
\item $d_H(x)=d_H(y)=0$, $N_D^+(x)=\{y\}$ and $N_D^+(y)=\emptyset$.
\item Each component of $\aug$ is a path of length at most $2$.
\end{enumerate}

For an edge $e\ne xy$ with both ends on $C$, a nice pair of $G-e$ with respect to $(G;x,y)$ is defined in the same way, except that $e$ is left \emph{unassigned}: it is neither coloured red nor oriented.
The boundary vertices are still the vertices of $C$.
\end{definition}

As $H$ is a subgraph of $\aug$, it follows from (N3) that each component of $H$ is a path of length at most $2$, it also follows from (N3) that each full vertex $v$ is incident with at most one red edge.

Instead of proving Theorem~\ref{main} directly, we prove the following more technical result.
In this result, one edge of $G$ is left unassigned.
The vertices of this edge lie on $C$, but the edge may be a chord of $C$.

\begin{theorem}\label{boundary}
Assume $(G;x,y)$ is a rooted near-triangulation with boundary cycle $C$.
Then for each vertex $z\in V(C)-\{x,y\}$, the graph $G-r(z)z$ has a nice pair $(D,H)$ with respect to $(G;x,y)$ such that
\[
   d_D^+(z)+d_H(z)\le1 .
\]
\end{theorem}

Theorem~\ref{boundary} will be proved in the next section.
For a particular choice of $z$, the unassigned edge can be oriented, and then we obtain a nice pair of the whole graph $G$.

\begin{corollary}\label{whole}
Every rooted near-triangulation $(G;x,y)$ has a nice pair $(D,H)$ of $G$ with respect to $(G;x,y)$.
\end{corollary}

\begin{proof}
Let $C$ be the boundary cycle of $G$ and let $q$ be the vertex following $x$ on $P=C-xy$.
Then $q\ne y$ and $r(q)=x$.
By Theorem~\ref{boundary}, $G-xq$ has a nice pair $(D',H)$ with $d_{D'}^+(q)+d_H(q)\le1$.
Let $D=D'+(q,x)$.
By (N2), the only vertex that can be reached from $x$ by a directed path of $D'$ is $y$. Hence $D$ is acyclic.

If $d_{D'}^+(q)=0$, then $d_D^+(q)=1$, so $q$ is not full and no virtual leaf is added or deleted.
If $d_{D'}^+(q)=1$, then $d_H(q)=0$ and $d_D^+(q)=2$.
Thus $q$ becomes full, and the only change is that a virtual leaf $q^*$ is attached to the isolated vertex $q$, forming the component $qq^*$.
In both cases, (N1)--(N3) hold for $(D,H)$.
\end{proof}

\begin{proof}[Proof of Theorem~\ref{main} using Theorem~\ref{boundary}]
Assume $G$ is a planar graph.
If $|V(G)|\le2$, then let $H$ be the spanning subgraph of $G$ with no edges.
Assume $|V(G)|\ge3$.
By adding edges, we extend $G$ to a planar triangulation $G'$ with $V(G')=V(G)$.
Then $G'$ is a near-triangulation.
Let $xy$ be an edge of the boundary cycle of $G'$.
By Corollary~\ref{whole}, $G'$ has a nice pair $(D',H')$ with respect to $(G';x,y)$.

Let $H$ be the spanning subgraph of $G$ with edge set $E(H')\cap E(G)$, and let $D$ be the restriction of $D'$ to $G-E(H)$.
By (N3), each component of $H'$ is a path of length at most $2$.
Hence each component of $H$ is a path of length at most $2$.
By (N1), $D$ is an acyclic orientation of $G-E(H)$ of maximum out-degree at most $3$. Therefore $G-E(H)$ is $3$-degenerate.
\end{proof}

\section{Proof of Theorem \ref{boundary}}\label{sec:proof}

We prove Theorem~\ref{boundary} by induction on $|V(G)|$.
Let $P=C-xy$, let $z\in V(C)-\{x,y\}$ and let $r=r_G(z)$ be the least neighbour of $z$ meet on $P$ from $x$ to $y$.

If $|V(G)|=3$, then $G$ is the triangle $xzy$ and $r=x$.
Let $D$ be the digraph with arcs $(x,y)$ and $(z,y)$, and let $H$ be the spanning subgraph of $G$ with no edges.
Then no vertex is full, $(D,H)$ is a nice pair of $G-xz$, and $d_D^+(z)+d_H(z)=1$.

Assume $|V(G)|\ge4$ and Theorem~\ref{boundary} and Corollary~\ref{whole} hold for rooted near-triangulations with fewer vertices.

\newpage
\noindent\textbf{Case 1.} \emph{$C$ has a chord.}

\begin{figure}[ht]
\centering
\begin{tikzpicture}[cho,scale=1.05]
\coordinate(x)at(-2.16,-.54);\coordinate(s)at(-1.28,-1.38);
\coordinate(a)at(0,-1.58);\coordinate(c)at(1.62,-.85);
\coordinate(d)at(1.62,.88);\coordinate(b)at(0,1.58);
\coordinate(y)at(-1.93,.82);
\path[draw,fill=black!5](x)--(s)--(a)--(b)--(y)--cycle;
\path[draw,fill=black!14](a)--(c)--(d)--(b)--cycle;
\draw (x)--(a)--(y) (a)--(d);
\draw[seam](a)--(b) (x)--(y);
\markpt{a}{below}{a}\markpt{b}{above}{b}\markpt{x}{left}{x}\markpt{y}{left}{y}
\markpt{s}{below left}{}\markpt{c}{right}{}\markpt{d}{right}{}
\node at(-.7,.71){$G_1$};\node at(.62,.66){$G_2$};
\end{tikzpicture}
\caption{The chord $ab$ separates $G$ into $G_1$ and $G_2$.
The boundary cycles of $G_1$ and $G_2$ may have chords.}\label{chord}
\end{figure}
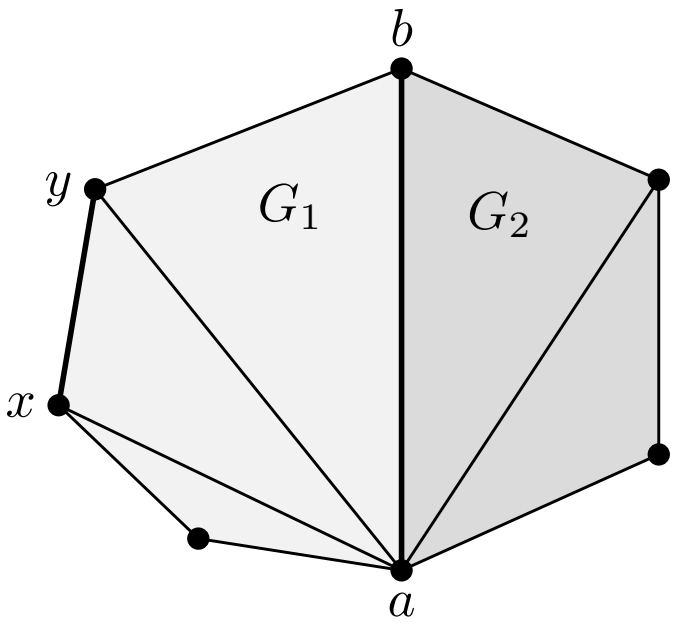

\smallskip
Let $ab$ be a chord of $C$ with $a<b$.
The chord $ab$ splits $C$ into two cycles $C_1$ and $C_2$.
Assume that $xy\in E(C_1)$.
For $i=1,2$, let $G_i$ be the subgraph of $G$ consisting
of all vertices and edges on or inside $C_i$;
see Figure~\ref{chord}.
Then $G_1$ and $G_2$ are near-triangulations, $V(G_1)\cap V(G_2)=\{a,b\}$ and $E(G_1)\cap E(G_2)=\{ab\}$.
The boundary cycles $C_1$ of $G_1$ and $C_2$ of $G_2$ satisfy
\[
  C_1-xy=P[x,a]\cup ab\cup P[b,y]\quad\text{and}\quad C_2-ab=P[a,b].
\]
We consider the rooted near-triangulations $(G_1;x,y)$ and $(G_2;a,b)$.
Note that the orders of the boundary vertices of $G_1$ and of $G_2$ agree with the order $<$ of $V(C)$, and that a vertex of $G_i$ is a boundary vertex of $G_i$ if and only if it is a boundary vertex of $G$.

Let $i=2$ if $a<z<b$, and let $i=1$ otherwise.
Then $z$ is a boundary vertex of $G_i$ and is not a root of $G_i$.
We shall show that
\begin{equation}\label{eq:r}
   r=r_{G_i}(z)\in G_i .
\end{equation}
If $z\notin\{a,b\}$, then all the neighbours of $z$ are in $G_i$, because an edge joining $z$ to a vertex not in $G_i$ would cross the chord $ab$.
Hence $N_{G_i}(z)\cap V(C_i)=N_G(z)\cap V(C)$, and \eqref{eq:r} holds.
Assume $z\in\{a,b\}$.
Then $i=1$.
If $z=a$, then $r<a$.
If $z=b$, then $r\le a$, as $a$ is a neighbour of $b$.
In both cases, $r$ is a vertex of $P[x,a]$, and hence a vertex of $G_1$.
So the edge $rz$ is contained in $G_1$.
As $N_{G_1}(z)\cap V(C_1)\subseteq N_G(z)\cap V(C)$, we conclude that \eqref{eq:r} holds.

By the induction hypothesis, $G_i-rz$ has a nice pair $(D_i,H_i)$ with
$d_{D_i}^+(z)+d_{H_i}(z)\le1$, and $G_{3-i}$ has a nice pair $(D_{3-i},H_{3-i})$.
Here $(D_1,H_1)$ is nice with respect to $(G_1;x,y)$ and $(D_2,H_2)$ with respect to $(G_2;a,b)$.
Observe that $rz\ne ab$ if $i=2$.
Thus $ab$ is never left unassigned in $G_2$, and by (N2), $(a,b)$ is an arc of $D_2$.
Let
\[
   D=D_1\cup\bigl(D_2-(a,b)\bigr)\quad\text{and}\quad H=H_1\cup H_2 .
\]
Unless $i=1$ and $rz=ab$, the edge $ab$ belongs to $H_1$ or is oriented in $D_1$.
Thus $D$ is an orientation of $(G-rz)-E(H)$.
We shall show that $(D,H)$ is a nice pair of $G-rz$ with respect to $(G;x,y)$.

For $j=1,2$, form $\aug_j$ from $H_j$ using $D_j$ and the boundary cycle $C_j$ of $G_j$.
By (N2) for $(D_2,H_2)$, the vertices $a$ and $b$ have no out-neighbours in $D_2-(a,b)$, and they are isolated vertices of $\aug_2$.
As $a$ and $b$ are the only common vertices of $G_1$ and $G_2$, and neither of them has an out-neighbour in $D_2-(a,b)$, every directed cycle of $D$ is contained in $D_1$ or in $D_2$.
Hence $D$ is acyclic.
For each vertex $v$ of $G$, let $j=1$ if $v\in V(G_1)$ and $j=2$ otherwise.
Then
\[
   d_D^+(v)=d_{D_j}^+(v)\quad\text{and}\quad d_H(v)=d_{H_j}(v).
\]
So (N1) and (N2) hold for $(D,H)$, a vertex is full with respect to $(D,H)$ if and only if it is full with respect to $(D_1,H_1)$ or $(D_2,H_2)$, and $d_D^+(z)+d_H(z)\le1$.
It follows that $\aug=\aug_1\cup\aug_2$.
As $a$ and $b$ are isolated vertices of $\aug_2$, each of its components is a component of $\aug_1$ or of $\aug_2$.
So (N3) holds for $(D,H)$.
This completes the proof of Case~1.

\medskip
\noindent\textbf{Case 2.} \emph{$C$ has no chord.}

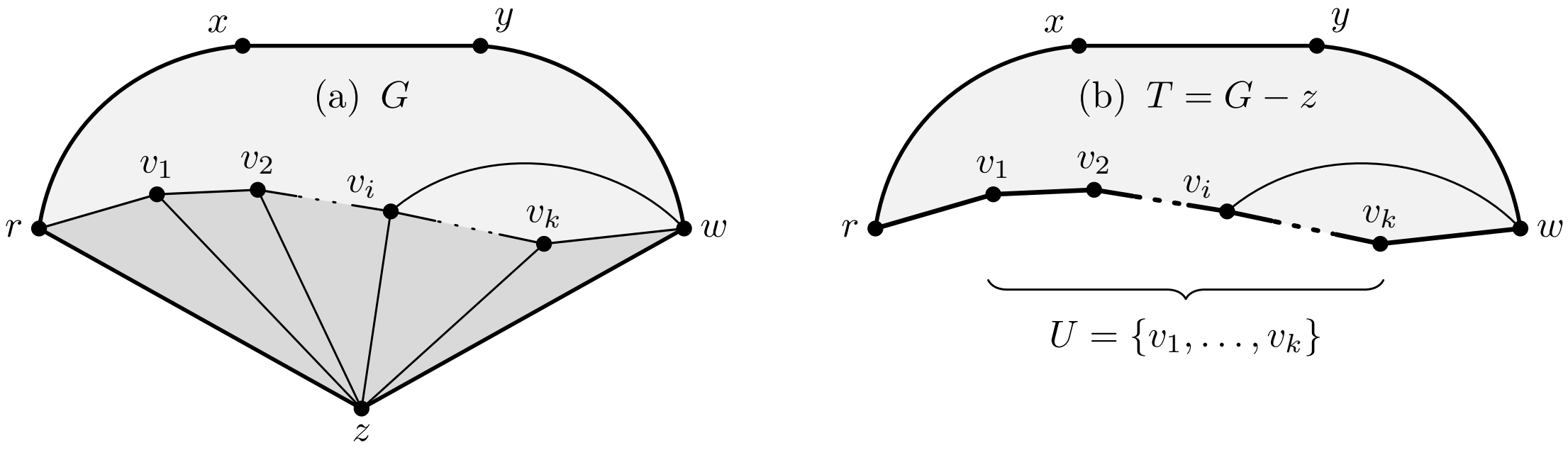
\begin{figure}[ht]
\centering
\begin{tikzpicture}[cho,x=.94cm,y=.84cm]
\foreach \j in {0,1}{
\begin{scope}[xshift=\j*7.8cm]
\coordinate(x)at(-1.18,1.68);\coordinate(y)at(1.18,1.68);
\coordinate(r)at(-3.2,-.35);\coordinate(w)at(3.2,-.35);
\coordinate(z)at(0,-2.35);
\coordinate(p)at(-2.03,.03);\coordinate(q)at(-1.03,.08);
\coordinate(u)at(.29,-.16);\coordinate(t)at(1.81,-.52);
\def\roof{(r)..controls(-3.04,.84)and(-2.19,1.59)..(x)--(y)
 ..controls(2.19,1.59)and(3.04,.84)..(w)}
\fill[black!5]\roof--(t)--(u)--(q)--(p)--cycle;
\draw[seam]\roof;
\draw (u)..controls(1.17,.69)and(2.53,.45)..(w);
\ifnum\j=0
 \fill[black!15](r)--(p)--(q)--(u)--(t)--(w)--(z)--cycle;
 \draw[seam](r)--(z)--(w);
 \foreach \v in {p,q,u,t}{\draw (z)--(\v);}
 \markpt{z}{below}{z}
 \tikzset{rim/.style={line width=.60pt}}
\else
 \tikzset{rim/.style={line width=1.25pt}}
\fi
\draw[rim](r)--(p)--(q) (t)--(w);
\foreach \s/\d in {q/u,u/t}{
\draw[rim](\s)--($(\s)!.29!(\d)$) ($(\s)!.71!(\d)$)--(\d);
\draw[loosely dotted,rim]($(\s)!.31!(\d)$)--($(\s)!.69!(\d)$);}
\markpt{x}{above left}{x}\markpt{y}{above right}{y}
\markpt{r}{left}{r}\markpt{w}{right}{w}
\markpt{p}{above}{v_1}\markpt{q}{above}{v_2}
\markpt{u}{above left}{v_i}\markpt{t}{above}{v_k}
\node at(0,1.10){\ifnum\j=0 (a)\enspace $G$\else (b)\enspace $T=G-z$\fi};
\ifnum\j=1
 \draw[decorate,decoration={brace,mirror,amplitude=5pt,raise=2pt}]
       (-2.08,-.84)--(1.84,-.84) node[midway,below=10pt]{$U=\{v_1,\ldots,v_k\}$};
\fi
\end{scope}}
\end{tikzpicture}
\caption{The near-triangulations $G$ and $T=G-z$ in Case~2.
The boundary cycles are drawn in bold.
In $T$, the edge $v_kw$ lies on $B$, and an edge $v_iw$ with $i<k$ is a chord of $B$.
The other edges are not shown.}\label{fan}
\end{figure}

\smallskip
In this case, $r$ is the vertex preceding $z$ on $P$.
Let $w$ be the vertex following $z$ on $P$.
It is possible that $r=x$ or $w=y$.
Let
\[
    r,\ v_1,\ v_2,\ \ldots,\ v_k,\ w
\]
be the neighbours of $z$, listed in the order in which they occur around $z$ from $r$ to $w$ through the bounded faces incident with $z$ (as indicated in Figure ~\ref{fan}).
As each bounded face is a triangle, any two consecutive vertices in this list are adjacent.
Assume $k=0$.
Then the triangle $rzw$ bounds a face of $G$.
If $rw$ is an edge of $C$, then $C$ is the triangle $rzw$ and $G=C$ has only three vertices.
Otherwise $rw$ is a chord of $C$.
In both cases we arrive at a contradiction.
Thus $k\ge1$.
Let $U=\{v_1,v_2,\ldots,v_k\}$.
Each vertex of $U$ is an interior vertex of $G$, for otherwise $zv_i$ is a chord of $C$ for some $i$.

Let $T=G-z$.
As $G$ is $2$-connected, $T$ is connected. The boundary of the outer face of $T$ is obtained from $C$ by replacing the path $rzw$ with the path $rv_1v_2\ldots v_kw$.
As the vertices of $U$ are distinct interior vertices of $G$, this boundary is a cycle $B$; see Figure~\ref{fan}.
So $T$ is connected and every face of $T$ is bounded by a cycle.
This implies that $T$ is $2$-connected.
Therefore $T$ is a near-triangulation with boundary cycle $B$, and
\[
   B-xy=P[x,r]\cup rv_1v_2\ldots v_kw\cup P[w,y].
\]
The vertices of $U$ are boundary vertices of $T$ and interior vertices of $G$.
Each of the other vertices of $T$ is a boundary vertex of $T$ if and only if it is a boundary vertex of $G$.

\medskip
\noindent\textbf{Case 2.1.} \emph{$w=y$.}

\smallskip
By Corollary~\ref{whole}, $T$ has a nice pair $(D_0,H_0)$ with respect to $(T;x,y)$.
Let $D$ be obtained from $D_0$ by adding the vertex $z$, the arc $(z,y)$ and the arcs $(v,z)$ for all $v\in U$, and let $H$ be obtained from $H_0$ by adding $z$ as an isolated vertex.
Then $D$ is an orientation of $(G-rz)-E(H)$.
As $y$ has no out-neighbour and $y$ is the only out-neighbour of $z$, $D$ is acyclic.
Each vertex $v\in U$ is an interior vertex of $G$ and $d_D^+(v)=d_{D_0}^+(v)+1\le3$.
The out-degrees of the other vertices of $T$ do not change.
So (N1) and (N2) hold, and $d_D^+(z)+d_H(z)=1$.
The vertex $z$ is not full, and no vertex of $U$ is full with respect to $(D,H)$.
Hence $\aug$ is obtained from $\aug_0$ by deleting the virtual leaves at vertices of $U$ and adding $z$ as an isolated vertex.
So (N3) holds.

\medskip
\noindent\textbf{Case 2.2.} \emph{$w\ne y$.}

\smallskip
Then $w$ is a boundary vertex of $T$ which is not a root.
Let $u=r_T(w)$.
The vertex $w$ is not adjacent to any vertex of $P[x,r]$, as such an edge would be a chord of $C$.
As $v_k$ is a neighbour of $w$, we conclude that $u\in U$.
Note that if $u\ne v_k$, then $uw$ is a chord of $B$.
By the induction hypothesis, $T-uw$ has a nice pair $(D_0,H_0)$ with respect to $(T;x,y)$ such that
\begin{equation}\label{eq:w}
   d_{D_0}^+(w)+d_{H_0}(w)\le1 .
\end{equation}
As the vertices of $U$ are boundary vertices of $T$, by (N1),
\begin{equation}\label{eq:U}
   d_{D_0}^+(v)\le2\quad\text{for each } v\in U .
\end{equation}
We extend $(D_0,H_0)$ to a pair $(D,H)$ for $G-rz$ in two steps.
We first orient $uw$. For each $v\in U\cup\{w\}$, we then either orient $vz$ or colour it red.

\smallskip
\noindent\emph{Step 1: the edge $uw$.}
If $D_0$ contains a directed path from $w$ to $u$, then let $D_0'=D_0+(w,u)$.
Otherwise let $D_0'=D_0+(u,w)$.
In the former case, $D_0$ contains no directed path from $u$ to $w$, as $D_0$ is acyclic.
In the latter case, $D_0$ contains no directed path from $w$ to $u$.
So $D_0'$ is acyclic.

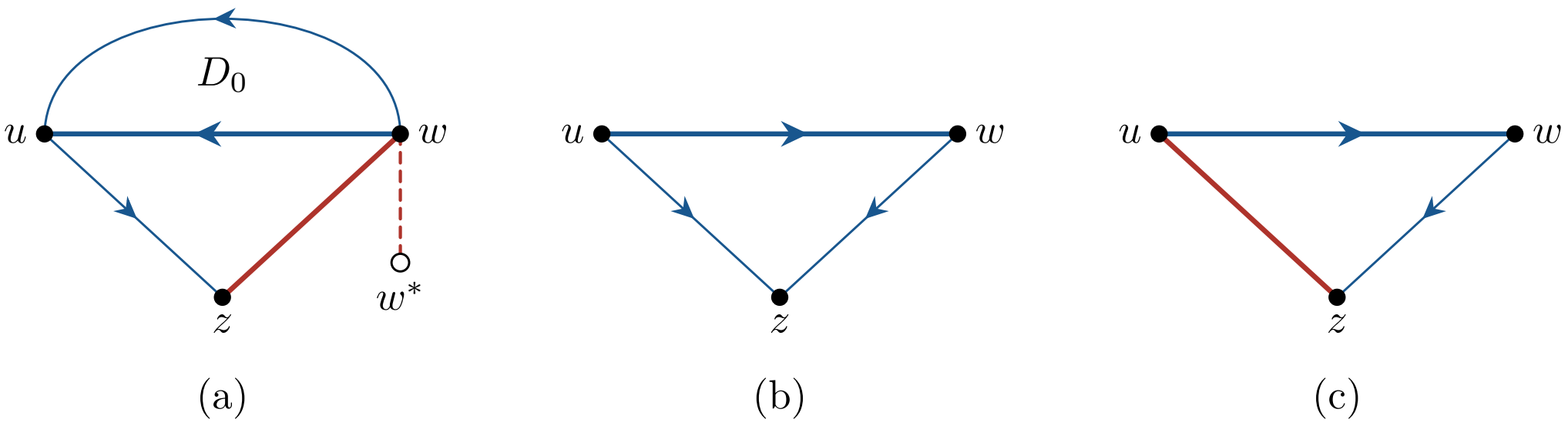
\begin{figure}[ht]
\centering
\begin{tikzpicture}[cho,yscale=.85,xscale=.92]
\foreach \i in {0,1,2}{
\begin{scope}[xshift=\i*5.2cm]
\coordinate (u) at (-1.66,0);\coordinate (w) at(1.66,0);\coordinate(z)at(0,-1.65);
\ifnum\i=0
  \draw[oldarr](w)..controls(1.64,1.55)and(-1.62,1.55)..(u);
  \node at(0,.60){$D_0$};
  \draw[newarr](w)--(u);\draw[oldarr](u)--(z);
  \draw[edgered,line width=1.25pt](w)--(z);
  \draw[subp,edgered,thick](w)--(1.66,-1.3);\emptypt{1.66,-1.3}{below}{w^*}
\else
  \draw[newarr](u)--(w);\draw[oldarr](w)--(z);
  \ifnum\i=1
    \draw[oldarr](u)--(z);
  \else
    \draw[edgered,line width=1.25pt](u)--(z);
  \fi
\fi
\markpt{u}{left}{u}\markpt{w}{right}{w}\markpt{z}{below}{z}
\node at(0,-2.67){\ifcase\i (a)\or (b)\or (c)\fi};
\end{scope}}
\end{tikzpicture}
\caption{The assignment of the edges $uw$, $uz$ and $wz$ in Case~2.2.
}\label{directions}
\end{figure}

\smallskip
\noindent\emph{Step 2: the edges incident with $z$.}
We say a vertex $v\in U\cup\{w\}$ is \emph{saturated} if either $v\in U$ and $d_{D_0'}^+(v)=3$, or $v=w$ and $d_{D_0'}^+(v)=2$.
In other words, $v$ is saturated if its out-degree in $D_0'$ has reached the bound required by (N1) for $G$.
For each $v\in U\cup\{w\}$, if $v$ is not saturated, then we add the arc $(v,z)$, and if $v$ is saturated, then we let $vz$ be a red edge.
Let $(D,H)$ be the resulting pair; see Figure~\ref{directions}.

Let $t$ be the tail of the arc of $D_0'$ on the edge $uw$.
For $v\in(U\cup\{w\})-\{t\}$, we have $d_{D_0'}^+(v)=d_{D_0}^+(v)$, and hence by \eqref{eq:w} and \eqref{eq:U}, $v$ is not saturated.
Therefore at most one red edge is added in Step~2.
Moreover,
\begin{equation}\label{eq:sat}
\begin{minipage}{.86\linewidth}
$uz$ is a red edge if and only if $t=u$ and $d_{D_0}^+(u)=2$, and
$wz$ is a red edge if and only if $t=w$ and $d_{D_0}^+(w)=1$.
\end{minipage}
\end{equation}
Note that if $t=w$, then $D_0$ contains a directed path from $w$ to $u$, so $d_{D_0}^+(w)\ge1$, and hence $d_{D_0}^+(w)=1$ by \eqref{eq:w}.
Thus $wz$ is a red edge whenever $t=w$.

We shall show that $(D,H)$ is a nice pair of $G-rz$ with respect to $(G;x,y)$.

The vertex $z$ has no out-neighbour in $D$.
As $D_0'$ is acyclic, $D$ is acyclic.
By the construction, $d_D^+(v)\le3$ for each $v\in U$, $d_D^+(w)\le2$ and $d_D^+(z)=0$.
The out-degrees of the other vertices do not change, and each of them is a boundary vertex of $G$ if and only if it is a boundary vertex of $T$.
So (N1) holds.
As $w\ne y$ and $rz$ remains unassigned, neither $x$ nor $y$ is incident with an edge added in Steps~1 and~2.
So (N2) holds.
As at most one red edge is incident with $z$, we have $d_D^+(z)+d_H(z)\le1$.

It remains to verify (N3).
In forming $\aug_0$ from $H_0$ and $\aug$ from $H$, we use the boundary cycle $B$ of $T$ and the boundary cycle $C$ of $G$, respectively.
The vertices of $U$ are interior vertices of $G$ and $d_D^+(z)=0$.
So no vertex of $U\cup\{z\}$ is full with respect to $(D,H)$.
By \eqref{eq:w}, $w$ is not full with respect to $(D_0,H_0)$.
Each vertex of $G$ not in $U\cup\{z,w\}$ is full with respect to $(D,H)$ if and only if it is full with respect to $(D_0,H_0)$.
Therefore $\aug$ is obtained from $\aug_0$ by the following operations: delete the virtual leaves at the vertices of $U$; add the vertex $z$; add the red edge incident with $z$, if there is one; add the virtual leaf $w^*$, if $w$ is full with respect to $(D,H)$.

First we consider the vertex $w$.
If $d_{D_0}^+(w)=0$, then $D_0$ contains no directed path from $w$ to $u$.
Hence $t=u$ and $(w,z)$ is an arc of $D$.
So $d_D^+(w)=1$, the vertex $w$ is not full with respect to $(D,H)$, and $wz$ is not a red edge.
Assume $d_{D_0}^+(w)=1$.
By \eqref{eq:w}, $d_{H_0}(w)=0$, and hence $w$ is an isolated vertex of $\aug_0$.
If $t=u$, then $(w,z)$ is an arc of $D$ and $d_D^+(w)=2$.
So $w$ is full with respect to $(D,H)$, and the component of $\aug$ containing $w$ is the path $ww^*$.
If $t=w$, then by \eqref{eq:sat}, $wz$ is a red edge and $d_D^+(w)=2$.
As $wz$ is the only red edge incident with $z$ and $z$ is not full, the component of $\aug$ containing $w$ is the path $w^*wz$, which has length $2$.

Next we consider the case that $uz$ is a red edge.
By \eqref{eq:sat}, $t=u$ and $d_{D_0}^+(u)=2$.
So $u$ is full with respect to $(D_0,H_0)$, and the component $Q$ of $\aug_0$ containing $u$ is a path of length at most $2$ in which the virtual leaf $u^*$ is an end vertex.
In $\aug$, the virtual leaf $u^*$ is deleted, and $z$ is a new vertex whose only neighbour is $u$.
Hence the component of $\aug$ containing $u$ is obtained from $Q$ by replacing $u^*$ with $z$.
It is a path of the same length as $Q$.

Each of the remaining components of $\aug$ either consists of the single vertex $z$, or is obtained from a component of $\aug_0$ by deleting virtual leaves.
So it is a path of length at most $2$.
Hence (N3) holds for $(D,H)$.
This completes the proof of Theorem~\ref{boundary}. \qed

\begin{proof}[Proof of Corollary~\ref{match}]
Let $H$ be a spanning linear forest of $G$ as in Theorem~\ref{main}.
Let $M$ be a set of edges of $H$ which contains exactly one edge from each component of $H$ of length $2$, and contains no other edges.
Then $M$ is a matching.
As the components of $H$ of length $2$ are vertex-disjoint and each has $3$ vertices, $|M|\le\lfloor n/3\rfloor$.
Let $M'=E(H)-M$.
Then $M'$ contains exactly one edge from each component of $H$ of length $1$ or $2$, and hence $M'$ is also a matching.

Assume $F$ is a nonempty subgraph of $G-M$.
Then $F-M'$ is a subgraph of $G-E(H)$, and hence has a vertex $v$ of degree at most $3$.
As $M'$ is a matching, $v$ has degree at most $4$ in $F$.
Therefore $G-M$ is $4$-degenerate.
\end{proof}

\section*{Declaration of generative AI use}
We used GPT-6.3 Astra to polish the English and assist
in preparing the figures. We reviewed and revised the
manuscript and take full responsibility for its content.

\end{document}